\documentclass[reqno, 10pt, oneside]{amsart}
\usepackage{amsmath}
\usepackage{csquotes}
\usepackage{amsthm}
\usepackage{graphicx}
\usepackage{amsfonts}
\usepackage{quiver}
\usepackage{bookmark}
\usepackage{xcolor}
\usepackage[english]{babel}
\usepackage{graphicx}
\usepackage{fancyhdr}
\usepackage{tabularx}
\usepackage{mathtools}
\usepackage{mathrsfs}
\usepackage{enumitem}
\usepackage{float}
\usepackage{hyperref}
\usepackage{breakurl}
\usepackage{bbm}

\usepackage[
  backend=biber,
  style=alphabetic,
  maxnames=99,
  giveninits=false,
  doi=false,
  url=false,
  isbn=false,
  eprint=true
]{biblatex}

\renewbibmacro{in:}{}

\AtEveryBibitem{%
  \clearfield{issn}%
  \clearfield{isbn}%
  \clearfield{eisbn}%
  \clearfield{urlyear}
  \clearfield{urlmonth}
  \clearfield{urldate}%
  \clearfield{note}%
  \clearfield{month}%
  \clearlist{location}
   \clearlist{language}
   \clearfield{langid}

}

\DeclareFieldFormat[article]{title}{#1}
\DeclareFieldFormat[incollection]{title}{#1}
\DeclareFieldFormat[inproceedings]{title}{#1}
\DeclareFieldFormat[misc]{title}{#1}
\DeclareFieldFormat[article]{pages}{#1}
\DeclareFieldFormat[incollection]{pages}{#1}
\DeclareFieldFormat[inproceedings]{pages}{#1}
\DeclareFieldFormat{title}{\mkbibemph{#1}}
\DeclareFieldFormat[article]{title}{\mkbibemph{#1}}
\DeclareFieldFormat[book]{title}{\mkbibemph{#1}}
\DeclareFieldFormat[inbook]{title}{\mkbibemph{#1}}
\DeclareFieldFormat[incollection]{title}{\mkbibemph{#1}}
\DeclareFieldFormat[inproceedings]{title}{\mkbibemph{#1}}
\DeclareFieldFormat[misc]{title}{\mkbibemph{#1}}
\DeclareFieldFormat[thesis]{title}{\mkbibemph{#1}}

\newcommand{\spec}{\text{Spec}}

\newcommand{\Hom}{\text{Hom}}

\newcommand{\Ker}{\text{Ker}}

\newcommand{\Aut}{\text{Aut}}

\newcommand{\tamepi}{\pi_1^t}

\newcommand{\F}{\mathbb{F}}

\newcommand{\Z}{\mathbb{Z}}

\newcommand{\A}{\mathbb{A}}

\newcommand{\etpi}{\pi_1^{\text{\'et}}}

\usepackage{amsthm}

\theoremstyle{definition}
\newtheorem{theorem}{Theorem}[section]
\newtheorem{lemma}[theorem]{Lemma}

\theoremstyle{definition}

\theoremstyle{definition}

\theoremstyle{definition}

\theoremstyle{remark}
\newtheorem{remark}[theorem]{Remark}

\newtheorem*{aiusage}{AI Disclosure}

\usepackage[margin=1in]{geometry}

\title{The tame fundamental group of a product}

\author{Haochen Cheng}

\address{Department of Mathematics, Northwestern University}

\email{haochencheng2028@u.northwestern.edu}


\begin{document}

\maketitle

\begin{abstract}
Let $k$ be an algebraically closed field of positive characteristic, and let $X$ and $Y$ be connected, separated $k$-schemes of finite type. We prove the Künneth formula for (curve)-tame fundamental groups
\[
\tamepi(X\times Y, (\bar{x},\bar{y}))\cong \tamepi(X, \bar{x})\times \tamepi(Y, \bar{y}).
\]
\end{abstract}

\tableofcontents

\section{Introduction}

\begin{theorem}\label{main theorem}
Let $k$ be an algebraically closed field of positive characteristic, and let $X$ and $Y$ be connected, separated $k$-schemes of finite type. Let \(\bar{x}\) and \(\bar{y}\) be geometric points of \(X\) and \(Y\), respectively. Then the natural map
\[
    \tamepi(X\times Y, (\bar{x}, \bar{y}))\rightarrow \tamepi(X, \bar{x})\times \tamepi(Y, \bar{y})
\]
corresponding to the functor
\[
    \textbf{F\'Et}^t(X)\times \textbf{F\'Et}^t(Y)\rightarrow \textbf{F\'Et}^t(X\times Y), \qquad (U, V)\mapsto U\times V
\]
is an isomorphism.
\end{theorem}

Theorem~\ref{main theorem} extends de Jong's theorem \cite[Theorem~A.1]{jovinelly2026freecurvesfundamentalgroups}, which treats the case in which both $X$ and $Y$ are smooth. It gives a Künneth formula for finite tame covers of a product even when neither factor is proper. For the \'etale fundamental group, the following classical result requires one factor to be proper and makes no smoothness assumption.

\begin{theorem}[\cite{grothendieck1971revetements}, Chapter~X, Corollary~1.7]\label{sga}
Let \(k\) be an algebraically closed field, and let \(X\) and \(Y\)
be connected schemes over \(k\). Assume that \(X\) is proper over \(k\)
and that \(Y\) is locally Noetherian. Let \(\bar{x}\) and \(\bar{y}\) be geometric
points of \(X\) and \(Y\), respectively, with values in the same
algebraically closed extension \(K\) of \(k\). Then the natural homomorphism
\begin{equation}\label{kunneth}
        \pi_1(X\times_k Y,(\bar{x}, \bar{y}))
    \longrightarrow
    \pi_1(X,\bar{x})\times\pi_1(Y,\bar{y})
\end{equation}
corresponding to the functor
\[
    \textbf{F\'Et}(X)\times \textbf{F\'Et}(Y)\rightarrow \textbf{F\'Et}(X\times Y), \qquad (U, V)\mapsto U\times V
\]
is an isomorphism.
\end{theorem}

When neither $X$ nor $Y$ is proper, the Künneth formula \eqref{kunneth} can fail in positive characteristic. For example, suppose that $k$ has characteristic $p>0$ and consider $\A^2\cong \A^1\times \A^1$. Write $\A^2=\spec(k[x, y])$. The Artin--Schreier cover
\[
\pi: Y=\spec(k[x, y, z]/(z^p-z-xy))\rightarrow \A^2
\]
is finite and \'etale, since $f=z^p-z-xy$ satisfies
\[
\frac{\partial f}{\partial z} = pz^{p-1}-1=-1.
\]
Its Galois group is $\Z/p\Z$, with $a\in \F_p$ acting by $\sigma_a: z\mapsto z+a, x\mapsto x, y\mapsto y$. This connected Galois cover $Y$ of $\A^2$ corresponds to a surjective homomorphism $\chi: \etpi(\A^2)\twoheadrightarrow \Z/p\Z$.

Let $i_1: \A^1\rightarrow \A^2, x\mapsto (x, 0)$ and $i_2: \A^1\rightarrow \A^2, y\mapsto (0, y)$ be the inclusions of the coordinate axes. The pullbacks of $\pi$ along these inclusions are
\[
i_1^*\pi: i_1^*Y=\spec(k[x,z]/(z^p-z))\rightarrow \A^1,
\]
\[
i_2^*\pi: i_2^*Y=\spec(k[y,z]/(z^p-z))\rightarrow \A^1.
\]
Both covers are trivial, so both $i_1^*\chi$ and $i_2^*\chi$ are zero as homomorphisms $\etpi(\A^1)\rightarrow \Z/p\Z$.

If the projections $p_1: \A^2\rightarrow \A^1, (x,y)\mapsto x$ and $p_2: \A^2\rightarrow \A^1, (x,y)\mapsto y$ induced an isomorphism
\[
\etpi(\A^2)\cong \etpi(\A^1)\times \etpi(\A^1),
\]
then under the induced identification
\[
\Hom(\etpi(\A^2), \Z/p\Z)\cong \Hom(\etpi(\A^1), \Z/p\Z)\times \Hom(\etpi(\A^1), \Z/p\Z),
\]
the character $\chi$ would correspond to $(i_1^*\chi, i_2^*\chi)=(0,0)$. This contradicts the surjectivity of $\chi$.

\begin{remark}
This calculation also shows that the homomorphism $\etpi(\A^1)\rightarrow \etpi(\A^2)$ induced by either coordinate inclusion is not surjective, since the pullback of the connected cover $Y$ is disconnected. Thus a hyperplane inclusion in a smooth quasi-projective variety in positive characteristic need not induce a surjection on \'etale fundamental groups.
\end{remark}



\begin{aiusage}
ChatGPT-6.1 Sol suggested Lemma~\ref{lemma 3} and the main idea of its proof. The author takes full responsibility for the mathematical arguments and the final text. 
\end{aiusage}

\section{Preliminaries on (curve)-tame fundamental groups}

Let $C$ be a smooth connected curve over an algebraically closed field $k$ of characteristic $p>0$, and let $\overline{C}$ be its smooth compactification. Let $f: D\rightarrow C$ be a finite \'etale morphism. For each connected component of $D$, let $D'\rightarrow C$ be its Galois closure and let $\overline{D'}$ be the smooth compactification of $D'$. We say that $f$ is tamely ramified if, for every such component, the wild inertia group $P_{x'}$ is trivial at every point $x'\in\overline{D'}$ lying over a point $x\in \overline{C}\setminus C$. Here $P_{x'}\unlhd I_{x'}$ is a $p$-group, and $I_{x'}/P_{x'}$ has order prime to $p$.

The category of tamely ramified covers
\[
\textbf{F\'Et}^t(C)\subset \textbf{F\'Et}(C)
\]
is a Galois subcategory. For a fixed geometric point $\bar{y}$ of $C$, this inclusion induces a natural surjection of profinite groups
\[
\etpi(C, \bar{y})\twoheadrightarrow \tamepi(C, \bar{y}).
\]
We call $\tamepi(C, \bar{y})$ the tame fundamental group of $C$. In terms of the wild inertia groups, we have
\[
\tamepi(C, \bar{y})\cong \etpi(C, \bar{y})/\overline{\langle\langle P_x, x\in \overline{C}\setminus C \rangle\rangle}.
\]

More generally, let $X$ be a connected, separated $k$-scheme of finite type. We say that a finite \'etale cover $f: Y\rightarrow X$ is tamely ramified if, for every morphism $h: C\rightarrow X$ from a smooth connected curve, the pullback
\[
h': C\times_XY\rightarrow C
\]
is tamely ramified. For a fixed geometric point $\bar{y}$ of $X$, the tame fundamental group of $X$ is given by
\[
\tamepi(X, \bar{y})\cong \etpi(X, \bar{y})/\overline{\langle\langle h_*(P_x), x\in \overline{C}\setminus C, h:C\rightarrow X \rangle\rangle}.
\]
The equivalence
\[
\textbf{F\'Et}(X)\cong \textbf{FinSet}_{\etpi(X, \bar{y})}
\]
restricts to an equivalence
\[
\textbf{F\'Et}^t(X)\cong \textbf{FinSet}_{\tamepi(X, \bar{y})}.
\]
Thus $\textbf{F\'Et}^t(X)$ is a Galois category, and $\tamepi(X, \bar{y})$ is the automorphism group of its fibre functor at $\bar{y}$.

\begin{remark}
This notion of tameness is sometimes called curve-tameness. Suppose that $X$ admits a smooth compactification $X\hookrightarrow \overline{X}$ such that $D\coloneq \overline{X}\setminus X$ is a normal crossings divisor. Another definition calls a finite \'etale cover $Y\rightarrow X$ tamely ramified if the discrete valuation associated with each generic point $\eta_i$ of $D$ is tamely ramified in $K(Y)/K(X)$, that is, if $P_y=\{1\}$ for every $i$ and every $y$ over $\eta_i$. The two definitions agree by \cite[Theorem~1.1]{KerzSchmidt2010}.   
\end{remark}

In \cite[Theorem~A.1]{jovinelly2026freecurvesfundamentalgroups}, de Jong proved the following Künneth formula for the tame fundamental groups of smooth varieties.

\begin{theorem}[\cite{jovinelly2026freecurvesfundamentalgroups}, Theorem~A.1]\label{de jong tame}
Let $X$ and $Y$ be smooth varieties over $k$. Then the natural map
\[
    \tamepi(X\times Y, (\bar{x}, \bar{y}))\rightarrow \tamepi(X, \bar{x})\times \tamepi(Y, \bar{y})
\]
corresponding to the functor
\[
    \textbf{F\'Et}^t(X)\times \textbf{F\'Et}^t(Y)\rightarrow \textbf{F\'Et}^t(X\times Y), \qquad (U, V)\mapsto U\times V
\]
is an isomorphism.
\end{theorem}

The proof of Theorem~\ref{de jong tame} uses the tame Lefschetz theorems in \cite[Theorem~6.1, Proposition~6.2]{esnault2016lefschetz} to reduce to the case of a product of curves. Theorem~\ref{sga} suggests that the isomorphism should hold without a smoothness assumption. Once the smooth case is known, an argument with Galois categories should allow us to deduce Theorem~\ref{main theorem} from Theorem~\ref{de jong tame}.

\section{Proof of Theorem~\ref{main theorem}}

When a geometric point $\bar{x}$ of a scheme $X$ has been fixed, we write $\tamepi(X)$ for $\tamepi(X, \bar{x})$.

\begin{lemma}\label{lemma 1}
Let $X$ and $Y$ be connected, separated $k$-schemes of finite type. Suppose that for every finite tame cover $E\rightarrow X\times_kY$, there exist connected finite tame covers $X'\rightarrow X$ and $Y'\rightarrow Y$ such that $E_{|X'\times_kY'}$ is a trivial finite \'etale cover. Then
\[
    \tamepi(X\times Y)\cong \tamepi(X)\times \tamepi(Y).
\]
\end{lemma}

\begin{proof}
Fix $k$-rational points $\bar{x}\in X(k)$ and $\bar{y}\in Y(k)$. Let
\[
\Phi: \tamepi(X\times Y)\rightarrow \tamepi(X)\times \tamepi(Y)
\]
be the natural homomorphism induced by the projections $p_1:X\times Y\rightarrow X$ and $p_2: X\times Y\rightarrow Y$. These projections have sections $i_1: X\cong X\times \{\bar{y}\}\rightarrow X\times Y$ and $i_2: Y\cong \{\bar{x}\}\times Y\rightarrow X\times Y$, respectively. The composites $\Phi\circ(i_1)_*$ and $\Phi\circ(i_2)_*$ are the inclusions of the two factors, so $\Phi$ is surjective.

To prove injectivity, recall that the intersection of all open normal subgroups of a profinite group is trivial. It therefore suffices to show that $\Ker(\Phi)$ is contained in every open normal subgroup of $\tamepi(X\times Y)$.

Let $U\unlhd \tamepi(X\times Y)$ be an open normal subgroup, and let $E$ be the corresponding connected finite tame Galois cover of $X\times Y$. By assumption, there exist connected finite tame covers $X'\rightarrow X$ and $Y'\rightarrow Y$ such that $E_{|X'\times_kY'}$ is a trivial finite \'etale cover.

Let $T$ be the geometric fibre of $E$ at $(\bar{x},\bar{y})$, and let $\chi: \tamepi(X\times Y)\rightarrow \Aut(T)$ be its monodromy representation. The subgroup $\Phi^{-1}(\tamepi(X')\times \tamepi(Y'))$ corresponds to the cover $X'\times Y'$ of $X\times Y$. The restriction of $\chi$ to this subgroup is the monodromy action on the fibre of $E\times_{X\times Y}(X'\times Y')$. This action is trivial by assumption. Hence
\[
\Ker(\Phi)\leqslant \Phi^{-1}(\tamepi(X')\times \tamepi(Y'))\leqslant \Ker(\chi) = U.
\]

\end{proof}

\begin{lemma}\label{lemma 2}
Let $f: X\rightarrow T$ be a morphism of schemes with geometrically connected fibres, and let $s: T\rightarrow X$ be a section of $f$. For any two finite \'etale covers $A$ and $B$ of $X$, the restriction map
\[
s^*: \Hom_X(A, B)\rightarrow \Hom_T(s^*A, s^*B)
\]
is injective.
\end{lemma}

\begin{proof}

Let $H\coloneq \underline{\Hom}_X(A, B)$ be the Hom scheme. Since $A$ and $B$ are finite \'etale over $X$, so is $H$.

Let $u,v\in \Hom_X(A,B)=H(X)$ be two morphisms such that $s^*u=s^*v$. They correspond to sections $\tilde{u}, \tilde{v}: X\rightarrow H$. Let $W=\text{Eq}(\tilde{u}, \tilde{v})$ be their equalizer in $X$. Since $H$ is finite \'etale over $X$, $W$ is both open and closed in $X$. The equality $s^*u=s^*v$ gives $s(T)\subseteq W$.

For every geometric point $\bar{t}$ of $T$, the fibre $W_{\bar{t}}$ is open and closed in $X_{\bar{t}}$ and contains $s(\bar{t})$. Since $X_{\bar{t}}$ is connected, $W_{\bar{t}}=X_{\bar{t}}$. Thus $W=X$, and $u=v$.
\end{proof}

\begin{lemma}\label{lemma 3}
Let $P$ be a geometrically connected $k$-scheme of finite type, and fix a point $\bar{p}\in P(k)$. Let $q: T'\rightarrow T$ be a proper surjective morphism between $k$-schemes of finite type. Let $E\rightarrow P\times T$ be a finite \'etale cover, and let $F=(\{\bar{p}\}\times \text{id})^*E\rightarrow T$ be its restriction to the section defined by $\bar{p}$. Suppose that
\[
    E_{P\times T'}\cong p^*_{T'}F_{T'}.
\]
Then there exists an isomorphism
\[
    \alpha: E\overset{\cong}{\rightarrow} p^*_{T}F_{T}
\]
whose restriction to $\{\bar{p}\}\times T$ is $\text{id}_F$. If $E$ is a finite \'etale $G$-torsor and the given isomorphism over $P\times T'$ is $G$-equivariant, then $\alpha$ is also $G$-equivariant.
    
    \end{lemma}

\begin{proof}
Let
\[
\alpha':E_{P\times T'}\overset{\cong}{\rightarrow} p^*_{T'}F_{T'}
\]
be the given isomorphism. Postcomposing $\alpha'$ with $p_{T'}^*((\alpha'_{|\{\bar{p}\}\times T'})^{-1})$, we may assume that $\alpha'_{|\{\bar{p}\}\times T'}=\text{id}_{F_{T'}}$.

Lemma~\ref{lemma 2}, applied to the projection $P\times T'\rightarrow T'$ with section $s=\{\bar{p}\}\times\text{id}_{T'}$, shows that this normalized isomorphism is unique.

Let $T''\coloneq T'\times_TT'$, and let $r_1, r_2: T''\rightarrow T'$ be the two projections. Let $\theta_1: r_1^*E_{P\times T'}\cong r_2^*E_{P\times T'}$ and $\theta_2: r_1^*p_{T'}^*F_{T'}\cong r_2^*p^*_{T'}F_{T'}$ be the canonical isomorphisms over $P\times T''$. Consider the diagram
\[\begin{tikzcd}
	{r_1^*E_{P\times T'}} & {r_1^*p_{T'}^*F_{T'}} \\
	{r_2^*E_{P\times T'}} & {r_2^*p_{T'}^*F_{T'}}
	\arrow["{r_1^*\alpha'}"', from=1-1, to=1-2]
	\arrow["{\theta_1}", from=1-1, to=2-1]
	\arrow["{\theta_2}"', from=1-2, to=2-2]
	\arrow["{r_2^*\alpha'}", from=2-1, to=2-2]
\end{tikzcd}\]

The two composites agree on $\{\bar{p}\}\times T''$ by normalization. Lemma~\ref{lemma 2} therefore shows that the diagram commutes. By descent along the proper surjective morphism $P\times T'\rightarrow P\times T$, the isomorphism $\alpha'$ descends to a unique normalized isomorphism $\alpha: E\cong p_T^*F_T$. The assertion about $G$-equivariance follows from the uniqueness of descent.

\end{proof}

\begin{theorem}\label{one smooth}
Let $X$ and $Y$ be connected, separated $k$-schemes of finite type, and assume that $X$ is smooth over $k$. Then
\[
    \tamepi(X\times Y)\cong \tamepi(X)\times \tamepi(Y).
\]
\end{theorem}

\begin{proof}
It suffices to choose $k$-rational base points $\bar{x}\in X(k)$ and $\bar{y}\in Y(k)$. By the theory of smooth alterations, there exists a proper surjective morphism
\[
    q: Y'=\bigsqcup_{i=1}^r Y_i'\rightarrow Y
\]
with each $Y_i'$ smooth and connected.

For each $i$, choose $\bar{y}_i'\in Y'_i(k)$ and set $\bar{y}_i=q(\bar{y}_i')\in Y(k)$. Let $E$ be a finite tame cover of $X\times Y$. By functoriality, each restriction $E_{|X\times \{\bar{y}_i'\}}$, taken via $q$ in the second factor, is a finite tame cover of $X\times \{\bar{y}_i'\}\cong X$. Choose an open subgroup $G_i\leqslant \tamepi(X)$ that acts trivially on the geometric fibre of $E_{|X\times \{\bar{y}_i'\}}$. For instance, one may take the kernel of the monodromy action on this fibre. Let $G'$ be the intersection of the kernels of the actions $\chi_i: \tamepi(X)\rightarrow \Aut(\tamepi(X)/G_i)$ given by left translation on the corresponding coset sets. Then $G'$ is an open normal subgroup contained in every $G_i$, so it corresponds to a connected finite tame Galois cover
\[
    r: P\rightarrow X
\]
that trivializes all the restrictions $E_{|X\times \{\bar{y}_i'\}}$.

The scheme $P$ is connected and is smooth because it is \'etale over $X$. Choose $\bar{p}\in P(k)$ above $\bar{x}$. Let $E_P\coloneq E\times_{X\times Y}(P\times Y)$ be the induced finite tame cover of $P\times Y$, and let $F\coloneq (\{\bar{p}\}\times\text{id}_Y)^*E_P\cong E_{|\{\bar{x}\}\times Y}$ be its restriction to $\{\bar{p}\}\times Y\cong Y$.

 By construction, $E_{P\times Y_i'}\coloneq E_P\times_{P\times Y}(P\times Y_i')$ is a finite tame cover of $P\times Y_i'$ for each $i$, and its restriction to $P\times \{\bar{y}_i'\}$ is trivial. Theorem~\ref{de jong tame} gives
\[
    \tamepi(P\times Y_i')\cong \tamepi(P)\times \tamepi(Y_i').
\]
It follows that $E_{P\times Y_i'}\cong p_{Y_i'}^*F_{Y_i'}$ as finite tame covers of $P\times Y_i'$. Taking the disjoint union gives $E_{P\times Y'}\cong p_{Y'}^*F_{Y'}$ over $P\times Y'$. By Lemma~\ref{lemma 3}, this yields an isomorphism
\[
    E_P\cong p_Y^*F.
\]
Let $Q\rightarrow Y$ be a connected finite tame Galois cover that trivializes $F$. Then $P\times Q$ trivializes $E$, and the theorem follows from Lemma~\ref{lemma 1}.
    
\end{proof}

\begin{proof}[Proof of Theorem~\ref{main theorem}]
We repeat the proof of Theorem~\ref{one smooth}. Since $Y_i'$ is smooth, Theorem~\ref{one smooth} applies to $Y_i'\times P$. Interchanging the factors gives the product formula for $P\times Y_i'$ used above. As in the preceding proof, we obtain $E_{P\times Y_i'}\cong p_{Y_i'}^*F_{Y_i'}$ as finite tame covers of $P\times Y_i'$, and the descent argument gives the result.
\end{proof}

\begin{remark}
We use the separatedness of $X$ and $Y$ to apply the smooth alteration theorem.
\end{remark}

\printbibliography

\end{document}